\documentclass[a4paper,11pt,oneside,reqno]{amsart}

\newcommand{\ArticleTitle}{A sharp $W^{s,p}$ threshold for Kraichnan's passive scalar}
\newcommand{\ArticleShortTitle}{Sobolev regularity of Kraichnan's passive scalar}
\newcommand{\ArticlePDFTitle}{A sharp W\string^\string{s,p\string} threshold for Kraichnan's passive scalar}
\newcommand{\ArticleAuthor}{Marco Bagnara}
\newcommand{\ArticleShortAuthor}{M. Bagnara}
\newcommand{\ArticleAffiliation}{Department of Mathematics, Imperial College London, UK.}
\newcommand{\ArticleEmail}{m.bagnara@imperial.ac.uk}
\newcommand{\Coauthor}{Umberto Pappalettera}
\newcommand{\ShortCoauthor}{U. Pappalettera}
\newcommand{\CoauthorAffiliation}{Departement Mathematik und Informatik, Universit\"at Basel, Spiegelgasse 1, CH-4051 Basel, Switzerland.}
\newcommand{\CoauthorEmail}{umberto.pappalettera@unibas.ch}
\newcommand{\ArticleKeywords}{Kraichnan model, passive scalar, Sobolev regularity, stochastic transport}
\newcommand{\ArticleDate}{}
\newcommand{\ArticleBibliography}{master}

\usepackage[T1]{fontenc}
\usepackage{amssymb}
\usepackage{mathtools}
\usepackage{bm}
\usepackage{mathrsfs}
\usepackage{microtype}
\usepackage{xcolor}
\usepackage{adjustbox}
\usepackage[a4paper,hmargin=25mm,vmargin=30mm]{geometry}
\IfFormatAtLeastTF{2026-06-01}{}{\IfFileExists{thmtools.sty}{\usepackage{thmtools}}{}}
\usepackage[foot]{amsaddr}

\usepackage[pdfdisplaydoctitle,colorlinks,
  urlcolor=blue,linkcolor=blue,citecolor=blue]{hyperref}
\usepackage[nameinlink,capitalise]{cleveref}

\newcommand{\E}{\mathbb{E}}
\newcommand{\F}{\mathcal{F}}
\renewcommand{\P}{\mathbb{P}}
\newcommand{\R}{\mathbb{R}}
\renewcommand{\S}{\mathbb{S}}
\newcommand{\T}{\mathbb{T}}

\newcommand{\dd}{\,\mathrm{d}}
\renewcommand{\setminus}{\smallsetminus}
\renewcommand{\leq}{\leqslant}
\renewcommand{\le}{\leqslant}
\renewcommand{\geq}{\geqslant}
\renewcommand{\ge}{\geqslant}

\hypersetup{
  pdftitle={\ArticlePDFTitle},
  pdfauthor={\ArticleAuthor\ and \Coauthor},
  pdfkeywords={\ArticleKeywords}
}

\theoremstyle{plain}
\newtheorem{theorem}{Theorem}[section]
\newtheorem{corollary}[theorem]{Corollary}
\newtheorem{lemma}[theorem]{Lemma}

\theoremstyle{definition}

\theoremstyle{remark}

\numberwithin{equation}{section}

\newcommand{\SetArticleTitle}[1]{\title[\ArticleShortTitle]{#1}}
\ExpandArgs{o}\SetArticleTitle{\ArticleTitle}
\author[\ArticleShortAuthor]{\ArticleAuthor}
\address[\ArticleShortAuthor]{\ArticleAffiliation}
\email{\ArticleEmail}
\author[\ShortCoauthor]{\Coauthor}
\address[\ShortCoauthor]{\CoauthorAffiliation}
\email{\CoauthorEmail}
\keywords{\ArticleKeywords}
\ExpandArgs{o}\date{\ArticleDate}

\begin{document}

\begin{abstract}
We study anomalous regularisation thresholds in $W^{s,p}(\mathbb{R}^d)$ for the incompressible Kraichnan model of passive scalar turbulence at zero molecular diffusivity, in dimension $d \ge 2$. For $\alpha\in(0,1)$ representing the spatial H\"older exponent of the driving velocity, we prove that there exists a deterministic initial datum in $L^1(\mathbb{R}^d)\cap L^\infty(\mathbb{R}^d)$ for which the associated solution does not belong to $L^p(\Omega\times[0,T];W^{s,p}(\mathbb{R}^d))$ for any $T>0$, $2<p<\infty$, and $s>0$ with $sp>2(1-\alpha)$. 
Together with the complementary result in \emph{Anomalous dissipation and regularization in isotropic Gaussian turbulence} (arXiv:2509.10211v2), this identifies a sharp regularity threshold for the solution map associated with the Kraichnan model.

\end{abstract}

\maketitle

\section{Introduction}

In Kraichnan's model for passive scalar turbulence \cite{Kraichnan1968}, a prescribed Gaussian velocity field, which is white in time and colored in space, advects a passive scalar $\theta$. On $\R^d$ with $d\ge2$, we formally write the velocity as the time derivative of a centred, divergence-free Brownian field $W$. Given a deterministic initial datum~$g \in L^2(\R^d)$, the formal Stratonovich equation is
\begin{equation} \label{eq:strat}
  \mathrm d\theta_t+\circ\,\mathrm dW_t\cdot\nabla\theta_t=0,
  \qquad \theta_0=g.
\end{equation}
The field $W$ is assumed to be incompressible, homogeneous and isotropic, with covariance
$\E[W_t(x)\otimes W_s(y)]=(t\wedge s)C(x-y)$. For a regularity exponent~$\alpha\in(0,1)$, we specify a particular choice of the covariance by
\begin{equation}\label{eq:cov}
  C(x):=c_{d,\alpha}\int_{\R^d}
  \frac{e^{i\xi \cdot x}}{(1+|\xi|^2)^{d/2+\alpha}}
  \left(I_d-\frac{\xi\otimes\xi}{|\xi|^2}\right)\dd\xi,
\end{equation}
where $c_{d,\alpha}$ is a renormalization constant that we can choose in such a way that $C(0)=2I_d$, i.e. twice the $d \times d$ identity matrix. 
As is customary in the literature, we work on a probability space $(\Omega,\F,\P)$, endowed with the augmented natural filtration $(\F_t)_{t\ge0}$ of~$W$, and we rigorously interpret \eqref{eq:strat} through its It\^o formulation
\begin{equation}\label{eq:transport}
  \mathrm d\theta_t+\mathrm dW_t\cdot\nabla\theta_t
  =\Delta\theta_t\dd t,
  \qquad \theta_0=g.
\end{equation}

Throughout the paper, we denote a solution of \eqref{eq:transport} by $\theta^g$, to emphasise its dependence on the initial condition.
More precisely, we will always consider a \emph{Wiener solution} of~\eqref{eq:transport}, i.e. a progressively measurable $L^2(\R^d)$-valued process $\theta^g$ that satisfies
\begin{align*}
    \E\left[\lVert \theta_t^g\rVert_{L^2}^2\right]\le\lVert g\rVert_{L^2}^2
\end{align*}
and $\mathbb{P}$-almost surely (here $\langle \, \cdot\, , \, \cdot \, \rangle$ denotes the spatial pairing) 
\begin{equation*}
  \langle \theta_t^g,\varphi\rangle
  =\langle g,\varphi\rangle+\int_0^t\langle \theta_r^g,\Delta\varphi\rangle\dd r
  +\int_0^t\langle \theta_r^g\nabla\varphi,\mathrm dW_r\rangle\, \qquad \forall \, \varphi\in C_c^\infty(\R^d),\, \forall \,t\ge 0.
\end{equation*}

For~\eqref{eq:transport}, existence of Wiener solutions and their uniqueness up to modification follow from~\cite[Propositions 2.4 and 2.5]{DrivasGaleatiPappalettera2025} (see also the earlier results \cite{LeJanRaimond2002,LototskiiRozovskii2004,Maurelli2011}). Moreover, by incompressibility of the noise, for every $1\le q\le\infty$ and $g\in L^2(\R^d)\cap L^q(\R^d)$ we have the almost sure contraction property~\cite[Proposition 2.6 and Remark 2.7]{DrivasGaleatiPappalettera2025}
\begin{equation}\label{eq:contraction}
  \sup_{t\ge0}\lVert \theta_t^g\rVert_{L^q}\le\lVert g\rVert_{L^q}.
\end{equation}

Throughout the paper, we denote $L^q:=L^q(\R^d)$, with $1 \leq q \leq \infty$, when no ambiguity arises.

\subsection{Anomalous dissipation and  regularisation}
Owing to the incompressibility of the driving field, \eqref{eq:strat} formally preserves the $L^p$ norms of the initial datum: smooth transport evolves the initial condition by composing it with a measure-preserving diffeomorphism. 
Yet, for the rough velocities considered here, nontrivial solutions exhibit a decrease in their mean squared $L^2$ norm while gaining (or retaining) some fractional spatial regularity, measured e.g.\ in the $L^2$-based Sobolev scale $H^s:=H^s(\R^d)$, for some $s>0$, or their homogeneous counterparts $\dot H^s:=\dot H^s(\R^d)$. 
These phenomena are known as \emph{anomalous dissipation} and \emph{anomalous regularisation}, respectively. 

The term ``anomalous'' emphasises that neither phenomenon can occur under advection by a smooth incompressible velocity field.
It is worth mentioning that we can, in fact, describe the inviscid\footnote{The term $\Delta\theta$ in \eqref{eq:transport} corresponds to the Stratonovich--It\^o correction, and should not be interpreted as a dissipative term.} dynamics \eqref{eq:transport} directly, since the equation is well-posed in the class described above; when this is not possible, e.g. for transport equations advected by deterministic rough velocity fields, anomalous dissipation and regularisation are usually understood as \emph{persistence} of dissipation and regularisation along a vanishing diffusivity scheme for \eqref{eq:transport}.

These properties are closely related to the separation of particles released at the same point in the stochastic flows of kernels of Le Jan and Raimond~\cite{LeJanRaimond2002}. Considerable progress has recently been made in understanding these two phenomena. Rowan~\cite{Rowan2024} used the two-point equation to prove anomalous dissipation for the incompressible Kraichnan model on the torus. As for anomalous regularisation, building on the negative Sobolev estimates of Coghi and Maurelli~\cite{CoghiMaurelli2026} (see also \cite{JiaoLuo2025Euler}), Galeati, Grotto and Maurelli~\cite{GaleatiGrottoMaurelli2026} proved a gain of $1-\alpha$ derivatives, from $\dot H^{-s}$ to $\dot H^{1-\alpha-s}$ in the time-integrated mean-square sense, for every $0<s<d/2$. This shows that even distributional data can give rise to solutions of positive Sobolev regularity. For $L^2$ initial data, Drivas, Galeati and Pappalettera~\cite[Theorem 1.3]{DrivasGaleatiPappalettera2025} identified a sharp regularity threshold. They proved that, for every nonzero $g\in L^2$ and $T>0$, it holds 
\begin{equation} \label{eq:2reg}
  \int_0^T\E\lVert \theta_t^g\rVert_{H^s}^2\dd t < \infty  \iff s<1-\alpha.
\end{equation}
Moreover, for a wide class of Kraichnan models in $\T^d$, Rowan~\cite{Rowan2025} proved and used anomalous regularisation to derive the Obukhov--Corrsin spectrum of the passive scalar.  We also mention that related anomalous regularisation estimates have been obtained for passive vectors subject to stretching in the Kazantsev--Kraichnan model~\cite{BagnaraGrottoMaurelli2024} and for two-dimensional active scalars driven by rough transport noise~\cite{JiaoLuo2025mSQG,BagnaraGaleatiMaurelli2025,JiaoLuo2026Boussinesq,BagnaraGaleati2026,GaleatiLuongoPappalettera2026,LuoTang2026}.

\subsection{Higher moments and intermittency}

The sharp threshold \eqref{eq:2reg} concerns the regularity of the solution as measured through its norm in the space
\begin{align*}
L^2_{\omega,T} H^s  :=
L^2\bigl(\Omega \times [0,T];H^s \bigr).
\end{align*}
This constitutes the special $p=2$ case of the more general class of norms
\begin{align*}
 L^p_{\omega,T}W^{s,p} :=
 L^p\bigl(\Omega\times[0,T];W^{s,p}(\R^d)\bigr),
 \quad
 2<p<\infty,
\end{align*}
where $W^{s,p}$ denotes the inhomogeneous Sobolev space, with the Sobolev--Slobodeckij convention for noninteger orders.

By analogy with \eqref{eq:2reg}, it is natural to ask how the sharp regularity threshold for $s$ depends on the value of $p$ when $p \neq 2$. In the positive direction, we recall that Drivas, Galeati and Pappalettera~\cite[Corollary 4.5]{DrivasGaleatiPappalettera2025} proved that 
\begin{equation}\label{eq:regularity}
  \int_0^T\E \left[ \lVert \theta_t^g\rVert_{W^{s,p}}^p \right]\dd t< \infty
\end{equation}
for every $g\in L^2\cap L^\infty$, whenever $p>2$ and $0<sp<2(1-\alpha)$.
The main result of this note (\cref{thm:main}) addresses the negative side of this question by showing that for each $p>2$, $T>0$ and $s>0$ with $sp>2(1-\alpha)$, there exists an initial datum $g$ for which \eqref{eq:regularity} fails.

This question is intimately linked with \emph{intermittency}.
Under the hypotheses of statistical stationarity, homogeneity and isotropy, the passive scalar increments $\delta_h \theta(x)=\theta(x+h)-\theta(x)$ are expected to behave like 
\begin{equation}\label{eq:expected-increments}
  \E\left[ |\delta_h\theta(x)|^p \right] \sim |h|^{\zeta_p},
\end{equation}
when $|h|$ is in the inertial range. For $p=2$, the exponent can be computed explicitly using the two-point self-correlation equation and amounts to  $\zeta_2=2(1-\alpha)$ ~\cite{FalkovichGawedzkiVergassola2001}.
Assuming the law of $\delta_h\theta/(\E|\delta_h\theta|^2)^{1/2}$ is independent of the spatial scale (at least in the inertial range in which \eqref{eq:expected-increments} is considered) one obtains the prediction (see, e.g.,~\cite[Eq.~(155)]{FalkovichGawedzkiVergassola2001})
\begin{equation} \label{eq:no-intermittency}
  \zeta_p=\frac p2\zeta_2.
\end{equation}
Deviations from \eqref{eq:no-intermittency} are called \emph{intermittency corrections} and have been widely studied in the physics literature. 
Following Kraichnan~\cite{Kraichnan1994}, perturbative calculations have shown anomalous exponents for either small $\alpha$~\cite{BernardGawedzkiKupiainen1996,GawedzkiKupiainen1995} or in high dimension \cite{ChertkovFalkovich1996}. 
We point out that these calculations are merely formal and concern the \emph{statistically stationary} regime, in which \eqref{eq:transport} is sustained by a large-scale forcing; as such, they do not apply, strictly speaking, to our unforced initial value problem \eqref{eq:transport}.
Moreover, the passive scalar generally lacks homogeneity and isotropy. 
Therefore, to make sense of a prediction such as \eqref{eq:expected-increments}, we integrate its left-hand side over space and time and average over directions. More precisely, we introduce
\begin{equation*}
  S_{p,T}^g(r):=\int_0^T\int_{\S^{d-1}}
    \E\lVert \delta_{re}\theta_t^g\rVert_{L^p}^p\dd\sigma(e)\dd t,
\end{equation*}
where $\sigma$ denotes the surface measure on the unit sphere.
For $0<s<1$, polar coordinates in the Gagliardo seminorm give the identity
\begin{equation}\label{eq:moments}
  \int_0^T\E\bigl[[\theta_t^g]_{W^{s,p}}^p\bigr]\dd t
  =\int_0^\infty S_{p,T}^g(r)\,\frac{\dd r}{r^{1+sp}}.
\end{equation}
Observe that, for $g\in L^2\cap L^p$, \eqref{eq:contraction} bounds $S_{p,T}^g(r)$ uniformly in $r$. Hence, a prediction of the form $S_{p,T}^g(r)\sim r^{\zeta_p}$ for $r \to 0$ would suggest a regularity threshold $s=\zeta_p/p$. 

A rigorous example of spatial intermittency in the deterministic setting was recently provided in \cite{HessChildsRowan2025}, where the authors construct a divergence-free velocity field for which the passive scalar exhibits spatial intermittency.
On the other hand, in the stochastic setting we recall \cite[Theorem~1.3]{DrivasGaleatiPappalettera2025}, showing that for $p=2$ and nonzero $g\in L^2$, one has  $S_{2,T}^g(r)\sim r^{2(1-\alpha)}$. Hence, for $p>2$ and $g\in L^2\cap L^\infty$, by \eqref{eq:contraction} we deduce
\begin{equation}\label{eq:interpolation}
  S_{p,T}^g(r)\le (2\lVert g\rVert_{L^\infty})^{p-2} S_{2,T}^g(r)
  =O(r^{2(1-\alpha)}),
\end{equation}
so that $\zeta_p\ge 2(1-\alpha)$ whenever $S_{p,T}^g(r)$ obeys a power law with exponent $\zeta_p$ as $r\to0$. 
This short interpolation argument is basically the proof of \cite[Corollary 4.5]{DrivasGaleatiPappalettera2025}.

\subsection{Main results}
Our result establishes the sharp regularity threshold in \eqref{eq:regularity} for $p>2$ and initial data in $L^1\cap L^\infty$. In particular, the exponent in \eqref{eq:interpolation} is optimal over this class.

\begin{theorem}\label{thm:main}
Let $d\ge2$, $\alpha \in (0,1)$, and $T>0$.  Fix $2<p<\infty$ and $s>0$ such that $sp>2(1-\alpha)$. 
Then there exists a deterministic $g\in L^1(\R^d)\cap L^\infty(\R^d)$ such that the Wiener solution of~\eqref{eq:transport} with covariance~\eqref{eq:cov} satisfies $\theta^g \notin L^p_{\omega,T}W^{s,p}$.
\end{theorem}

It is natural to ask whether we can choose $g$ independently of $p,s,T$ in \cref{thm:main}. In fact, as a consequence of a classical Baire category argument, we can show that the set of all such initial data is a dense $G_\delta$ set\footnote{Recall that a subset of a metric space is said to be a $G_\delta$ set if it is a countable intersection of open sets.} in $L^1\cap L^\infty$.
We have the following.
\begin{corollary}\label{cor:simultaneous}
Let $d\ge2$ and $\alpha\in(0,1)$. Then there exists a dense $G_\delta$ set $\mathcal G\subset L^1 \cap L^\infty $ such that, for every initial datum $g\in\mathcal G$, the associated Wiener solution of~\eqref{eq:transport} with covariance~\eqref{eq:cov} satisfies $\theta^g\notin L^p_{\omega,T}  W^{s,p}$ for every  $T>0$, $2<p<\infty$, and $s>0$ such that $sp>2(1-\alpha)$.
\end{corollary}

As a consequence of this result and \cite[Theorem 1.3 and Corollary 4.5]{DrivasGaleatiPappalettera2025} we have
\begin{equation*}
  s_p\coloneqq\sup\bigl\{s>0:\ \eqref{eq:regularity}\text{ holds } \forall\,g\in L^2\cap L^\infty\bigr\}
  =\frac{2(1-\alpha)}{p}.
\end{equation*}
Moreover, for any datum $g \in \mathcal{G}$ given by \cref{cor:simultaneous}, if the power law asymptotics $S_{p,T}^g(r)\sim r^{\zeta_p}$ holds as $r\to0$, then necessarily $\zeta_p=2(1-\alpha)$, violating \eqref{eq:no-intermittency}. 

Our results concern the regularity of the solution map $g\mapsto\theta^g$ on time intervals starting at time $t=0$. 
In particular, they neither imply nor suggest the failure of the corresponding regularity estimate on time intervals of the form $[\tau,T]$, with $0<\tau<T$.
Similarly, our results also give no information on the regularity of statistically stationary regimes of \eqref{eq:transport} with external forcing.

\section{Preliminary lemmas}

We preliminarily give \cref{lem:packet}, showing that for initial data, localised at frequencies of order~$k$, of the form
\begin{equation} \label{eq:g_k}
  g_k(x):=\phi(x)\cos(\pi kx_1),
  \qquad
  k \in \mathbb{N},
\end{equation}
with $\phi\in C_c^\infty(\R^d;\R) \setminus \{0\}$, the associated $\theta^{g_k}$ has spatial oscillations in the direction $h_k:=k^{-1}e_1$ (here $e_1$ denotes the first coordinate vector) that persist on a time scale of order~$k^{-2(1-\alpha)}$.
More precisely, over this time interval, the expected squared~$L^2$-norm of the spatial increment of $\theta^{g_k}$ in the direction $h_k$ remains uniformly bounded away from zero. In formulae:
\begin{equation}\label{eq:persistence}
  \E\left[\lVert \delta_{h_k}\theta_t^{g_k}\rVert_{L^2}^2\right] \ge \frac14\lVert \phi\rVert_{L^2}^2.
\end{equation}
This gives a lower bound on the time needed for the anomalous regularisation induced by the Kraichnan solution map to effectively damp these oscillations.

Before moving to the actual proof of \cref{lem:packet}, let us give some heuristic computations suggesting the numerology of the lemma. 
 
The time scale is suggested by the evolution of the two-point self-correlation
\begin{equation*}
  F_t^g(z):=\E\left[ \int_{\R^d}\theta_t^g(x+z)\theta_t^g(x)\dd x \right].
\end{equation*}
Indeed, by~\cite[Lemma 2.13]{DrivasGaleatiPappalettera2025}, $F^g$ solves, in the weak sense,
\begin{equation}\label{eq:correlation-strong}
  \partial_t F_t^g(z)=Q(z):D^2 F_t^g(z),
  \qquad Q(z):=C(0)-C(z),
\end{equation}
where we write $A:B=\sum_{i,j}A_{ij}B_{ij}$ for the matrix inner product.
The matrix $Q$ is symmetric, nonnegative and divergence-free by~\eqref{eq:cov}. Moreover, the decay of the Fourier spectrum of $C$ yields the following estimate~\cite[Lemma A.1]{DrivasGaleatiPappalettera2025}
\begin{equation}\label{eq:structure}
  0\le Q(z)\lesssim |z|^{2\alpha}I_d.
\end{equation}

To obtain an ansatz for the time scale, recall that~$\E\lVert \delta_h\theta_t^g\rVert_{L^2}^2=2\bigl(F_t^g(0)-F_t^g(h)\bigr)$. In particular, if~$g$ is localised at frequencies of order~$k$, then so is~$F_0^g$ (since translations of the argument in physical variables correspond to rotations in Fourier).
At points~$|z|\sim k^{-1}$, the bound~\eqref{eq:structure} gives~$Q(z)=O(k^{-2\alpha})$, while the two spatial derivatives contribute a factor of order~$k^2$. We thus expect the right-hand side of~\eqref{eq:correlation-strong} to be of order~$k^{2(1-\alpha)}$. This suggests that, for~$|h|\sim k^{-1}$, the difference~$F_t^g(0)-F_t^g(h)$ should remain bounded away from zero on a time scale of order~$k^{-2(1-\alpha)}$ provided it is initially of order one.

We now make this argument precise.
\begin{lemma}\label[lemma]{lem:packet}
Let $\phi\in C_c^\infty(\R^d;\R) \setminus \{0\}$ and let $g_k$ be defined by \eqref{eq:g_k}.
Then, there exist ~$\tau_0=\tau_0(d,\alpha)>0$ and~$k_0=k_0(d,\phi)\ge1$ such that \eqref{eq:persistence} holds true for every integer~$k\ge k_0$ and time~$0<t<\tau_0 k^{-2(1-\alpha)}$.
\end{lemma}

\begin{proof}
Consider a smooth probability density $\rho$ on $\R^d$, supported in~$\{1/8<|z|<1/6\}$, and let $\rho_k(z):=k^d\rho(kz)$.
Using discrete integration by parts we obtain
\begin{align*}
    \langle F_t^{g_k},\delta_{-h_k}\rho_k\rangle
    &=\langle \delta_{h_k}F_t^{g_k},\rho_k\rangle\\
    &=\int_{\R^d}\rho_k(z)\bigl(F_t^{g_k}(z+h_k)-F_t^{g_k}(z)\bigr)\dd z\\
    &=\int_{\R^d}\rho_k(z)\,\E\int_{\R^d}
      \theta_t^{g_k}(x)\,\delta_{h_k}\theta_t^{g_k}(x+z)\dd x\dd z.
\end{align*}

H\"older's inequality and \eqref{eq:contraction} then give
\begin{equation*}
  \begin{aligned}
    \bigl|\langle F_t^{g_k},\delta_{-h_k}\rho_k\rangle\bigr|
    &\le \bigl(\E\lVert \theta_t^{g_k}\rVert_{L^2}^2\bigr)^{1/2}
         \bigl(\E\lVert \delta_{h_k}\theta_t^{g_k}\rVert_{L^2}^2\bigr)^{1/2}\\
    &\le \lVert \phi\rVert_{L^2}\bigl(\E\lVert \delta_{h_k}\theta_t^{g_k}\rVert_{L^2}^2\bigr)^{1/2}.
  \end{aligned}
\end{equation*}

Therefore, in order to prove the lemma, we show that~$\langle F_t^{g_k},-\delta_{-h_k}\rho_k\rangle\ge\frac12\lVert \phi\rVert_{L^2}^2$ holds for every $k$ and $t$ as in the statement. 
This essentially follows by testing the weak formulation~\eqref{eq:correlation-strong} against~$-\delta_{-h_k}\rho_k$.
Indeed, since the rows and columns of $Q$ are divergence-free, for every $\psi\in C_c^\infty(\R^d\setminus\{0\})$ and $t\ge0$, we have
\begin{equation}\label{eq:weak}
  \langle F_t^g-F_0^g,\psi\rangle
  =\int_0^t\int_{\R^d} F_r^g(z)\,Q(z):D^2\psi(z)\dd z\dd r.
\end{equation}

Let us move to proving the desired lower bound. 
First, for all sufficiently large $k$, we claim that
\begin{equation}\label{eq:time0}
  \langle F_0^{g_k},-\delta_{-h_k}\rho_k\rangle
  \ge\frac34\lVert \phi\rVert_{L^2}^2.
\end{equation}

Indeed, by the change of variables $y=kz$, we obtain
\begin{align} \notag
    \langle F_0^{g_k},-\delta_{-h_k}\rho_k\rangle
    &=\int_{\R^d}\rho_k(z)\bigl(F_0^{g_k}(z)-F_0^{g_k}(z+h_k)\bigr)\dd z
    \\ 
    \label{eq:desired.pairing}
    &=
\int_{\R^d}\rho(y)\left(F_0^{g_k}\left(\frac{y}{k}\right)
      -F_0^{g_k}\left(\frac{y+e_1}{k}\right)\right)\dd y.
\end{align}
Moreover, by the definition of $F_0^{g_k}$,
\begin{align*}
  F_0^{g_k}(y/k)
  &=\int_{\R^d}\phi(x+y/k)\phi(x)\cos(\pi kx_1+\pi y_1)\cos(\pi kx_1)\dd x\\
  &=
  \int_{\R^d}\phi^2(x)\cos(\pi kx_1+\pi y_1)\cos(\pi kx_1)\dd x+R_k(y),
\end{align*}
where the remainder $R_k$ is defined as
\begin{align*}
R_k(y):=\int_{\R^d}\bigl(\phi(x+y/k)-\phi(x)\bigr)\phi(x)
     \cos(\pi kx_1+\pi y_1)\cos(\pi kx_1)\dd x.    
\end{align*}
By the fundamental theorem of calculus it holds
\begin{align*}
\phi(x+y/k)-\phi(x)=\int_0^1 (y/k)\cdot\nabla\phi(x+uy/k)\dd u.    
\end{align*}
Using $|\cos(\cdot)| \le 1$ and applying Cauchy--Schwarz inequality yields
\begin{align*}
|R_k(y)|\le \frac{|y|}{k}
    \int_0^1\lVert\nabla\phi(\cdot+uy/k)\rVert_{L^2}\lVert\phi\rVert_{L^2}\dd u
  =\frac{|y|}{k}\lVert\nabla\phi\rVert_{L^2}\lVert\phi\rVert_{L^2}.    
\end{align*}
Thus $R_k(y)=O(k^{-1})$ uniformly for $|y|\le2$. By the condition on the support of $\rho$, this bound on $R_k$ applies on both $y$ and $y+e_1$ in the integral \eqref{eq:desired.pairing}. Therefore, by the product formula 
\begin{align*} 
2\cos A\cos B=\cos(A-B)+\cos(A+B) 
\end{align*}
applied with $A=\pi kx_1+\pi y_1$ and $B=\pi kx_1$ we get for $|y| \le 2$
\begin{align} \label{eq:aux.01}
  F_0^{g_k}(y/k)
  &=\frac12\lVert \phi\rVert_{L^2}^2\cos(\pi y_1)
    +\frac12\int_{\R^d}\phi^2(x)\cos(2\pi kx_1+\pi y_1)\dd x+O(k^{-1}).
\end{align}

In addition, by integration by parts in~$x_1$:
\begin{align*}
    \left|\int_{\R^d}\phi^2(x)\cos(2\pi kx_1+\pi y_1)\dd x\right|
   \le \frac{\lVert\partial_1(\phi^2)\rVert_{L^1}}{2\pi k},
\end{align*}
so that we can absorb the second summand at the right-hand side of \eqref{eq:aux.01} into the $O(k^{-1})$. The same arguments apply to $F_0^{g_k}((y+e_1)/k)$, obtaining by \eqref{eq:desired.pairing}:
\begin{align}
\langle F_0^{g_k},-\delta_{-h_k}\rho_k\rangle
&=
\frac12 \lVert \phi\rVert_{L^2}^2 \int_{\R^d}\rho(y)\left(\cos(\pi y_1)
      -\cos(\pi (y_1+1))\right)\dd y
+O(k^{-1})
\\
&=
\lVert \phi\rVert_{L^2}^2 \int_{\R^d}\rho(y) \cos(\pi y_1)\dd y
+O(k^{-1}).
\end{align}

Since $\cos(\pi y_1)\ge\sqrt3/2$ on the support of $\rho$, we obtain, for some finite constant $C_\phi$ depending only on $\phi$,
\begin{align*}
  \langle F_0^{g_k},-\delta_{-h_k}\rho_k\rangle
  \ge \frac{\sqrt3}{2}\lVert\phi\rVert_{L^2}^2-\frac{C_\phi}{k},    
\end{align*}
and we can choose $k_0$ large enough that~\eqref{eq:time0} holds for all $k\ge k_0$.

In order to conclude the proof, observe that the test function~$-\delta_{-h_k}\rho_k$ is supported in~$\{0<|z|\le 2/k\}$ and satisfies
\begin{align*}
\lVert D^2\delta_{-h_k}\rho_k\rVert_{L^1}\le 2k^2\lVert D^2\rho\rVert_{L^1} .   
\end{align*}
Thus, testing~\eqref{eq:weak} with~$-\delta_{-h_k}\rho_k$ and using~\eqref{eq:structure}, we obtain
\begin{equation*} 
  \begin{aligned}
    \bigl|\langle F_t^{g_k}-F_0^{g_k},-\delta_{-h_k}\rho_k\rangle\bigr|
    &\le 
    \lVert F^{g_k}\rVert_{L^\infty}
    \left(\sup_{|z|\le 2/k}|Q(z)|\right)\lVert D^2\delta_{-h_k}\rho_k\rVert_{L^1} \, t\\
    &\le K_Q k^{2(1-\alpha)}\lVert \phi\rVert_{L^2}^2 \,t,
  \end{aligned}
\end{equation*}
for some constant $K_Q \in (0,\infty)$ depending only on $Q$.
Therefore, choosing $\tau_0=1/(4K_Q)$ and recalling \eqref{eq:time0}, we deduce that
\begin{align*}
\langle F_t^{g_k},-\delta_{-h_k}\rho_k\rangle\ge\frac12\lVert \phi\rVert_{L^2}^2    
\end{align*}
which concludes the proof.
\end{proof}

Next, we give the following lemma stating that the Kraichnan solution map, if taking values in $L^p_{\omega,T}W^{s,p}$ for every initial datum in $L^1\cap L^\infty$, is bounded and has closed graph.

\begin{lemma}\label{lem:graph}
Suppose that, for every $g \in L^1\cap L^\infty$, the unique Wiener solution $\theta^g$ of \eqref{eq:transport} satisfies $\theta^g \in L^p_{\omega,T}W^{s,p}$.
Then, the solution map 
\begin{align}
    L^1\cap L^\infty \ni g \mapsto \theta^g \in L^p_{\omega,T}W^{s,p}
\end{align} 
has closed graph and is bounded.
\end{lemma}
\begin{proof}
By linearity of \eqref{eq:transport} and~\eqref{eq:contraction}, the solution map is continuous from $L^1\cap L^\infty$ to $L^p(\Omega\times[0,T]\times\R^d)$. Indeed, for every $g\in L^1\cap L^\infty$,
\begin{equation}\label{eq:solution-p-bound}
  \lVert \theta^g\rVert_{L^p(\Omega\times[0,T]\times\R^d)}
  \le 
  T^{1/p}\lVert g\rVert_{L^p}
  \le
  T^{1/p}\lVert g\rVert_{L^1}^{1/p}\lVert g\rVert_{L^\infty}^{1-1/p}.
\end{equation}
Moreover, if $(g_n)_{n \in \mathbb{N}}$ is a sequence such that
\begin{align}
    g_n \to g& \quad \mbox{ in } L^1\cap L^\infty,
    \\
    \theta^{g_n} \to \Theta& \quad \mbox{ in } L^p_{\omega,T}W^{s,p},
\end{align}
then by~\eqref{eq:solution-p-bound} above and the embedding $L^p_{\omega,T}W^{s,p} \hookrightarrow L^p(\Omega\times[0,T]\times\R^d)$ we have $\Theta=\theta^{g}$, meant as identity in $L^p(\Omega\times[0,T]\times\R^d)$, and since both $\Theta$ and $\theta^g$ belong to $L^p_{\omega,T}W^{s,p}$ by assumption, the identity holds in this space, too. Thus the graph is closed, and boundedness follows by the closed graph theorem.
\end{proof}

\section{Proof of main results}

We are ready to give the proof of our main result.
\begin{proof}[Proof of \cref{thm:main}]
Since $2(1-\alpha)/p<1$ and $W^{s,p}\hookrightarrow W^{s',p}$ for $0<s'<s$, we may assume $s<1$ without loss of generality. 

For the sake of contradiction, suppose that $\theta^g\in L^p_{\omega,T}W^{s,p}$ for every $g\in L^1\cap L^\infty$. 
By \cref{lem:graph}, the solution map $g \mapsto \theta^g$ is then bounded from $L^1\cap L^\infty$ to $L^p_{\omega,T}W^{s,p}$.

Let $\phi,g_k,h_k$ be defined as in \cref{lem:packet}, and accordingly define $\tau_0,k_0$ as in the statement of the lemma. 
Applying H\"older's inequality on~$\Omega\times\R^d$ and using the contraction bound \eqref{eq:contraction}, we obtain
\begin{align*}
    \E\left[\lVert \delta_{h_k}\theta_t^{g_k}\rVert_{L^2}^2 \right]
    &\le 
    \bigl(\E\left[\lVert \delta_{h_k}\theta_t^{g_k}\rVert_{L^1}\right]\bigr)^{\frac{p-2}{p-1}}
    \bigl(\E\left[\lVert \delta_{h_k}\theta_t^{g_k}\rVert_{L^p}^p \right]\bigr)^{\frac{1}{p-1}}
    \\
    &\le 
    \bigl(2\lVert \phi\rVert_{L^1}\bigr)^{\frac{p-2}{p-1}}
         \bigl(\E \left[\lVert \delta_{h_k}\theta_t^{g_k}\rVert_{L^p}^p\right]\bigr)^{\frac{1}{p-1}}.
\end{align*}
Therefore, for~$k\ge k_0$ and~$0<t<\tau_0 k^{-2(1-\alpha)}$, the lower bound \eqref{eq:persistence} gives
\begin{equation*} 
  \E\left[\lVert \delta_{h_k}\theta_t^{g_k}\rVert_{L^p}^p\right]
  \ge
  \frac{(\lVert \phi\rVert_{L^2}^2/4)^{p-1}}{(2\lVert \phi\rVert_{L^1})^{p-2}}\gtrsim 1.
\end{equation*}
In particular, combining this bound with the classical translation estimate $\lVert \delta_{h_k}\theta_t^{g_k}\rVert_{L^p}\lesssim_{d,s,p}|h_k|^s \lVert \theta_t^{g_k}\rVert_{W^{s,p}}$ gives, for every integer $k$ large enough so that $\tau_0 k^{-2(1-\alpha)}\le T$:
\begin{align*} 
  \lVert \theta^{g_k}
  \rVert_{L^p(\Omega \times [0,T];W^{s,p})}^p
  &\gtrsim 
  |h_k|^{-sp}\int_0^{\tau_0 k^{-2(1-\alpha)}}\E\lVert \delta_{h_k}\theta_t^{g_k}\rVert_{L^p}^p\dd t
  \\
  &\gtrsim 
  k^{sp-2(1-\alpha)}\to\infty,
\end{align*}
as $k \to \infty$, by our choice of parameters $\alpha,p,s$. 
Since by construction $\|g_k\|_{L^1 \cap L^\infty} \le \| \phi \|_{L^1 \cap L^\infty}$, this contradicts the boundedness of the solution map stated in \cref{lem:graph}, reaching a contradiction.
\end{proof}

Let us conclude this section with the proof of \cref{cor:simultaneous}, which shows that the lack of regularity established in \cref{thm:main} holds generically in $L^1\cap L^\infty$, simultaneously for all admissible values of $p,s,T$.

Recall that a subset of a metric space is called \emph{nowhere dense} if its closure has empty interior, and \emph{meagre} if it is a countable union of nowhere dense sets.
By the Baire category theorem, in a complete metric space, every countable intersection of open dense sets is dense. We refer the reader to e.g. \cite[Chapter 5]{Rudin87} for details.

\begin{proof}[Proof of \cref{cor:simultaneous}]
As in the proof of \cref{thm:main}, we can suppose $s<1$ without loss of generality.
For every integer $n\ge1$, define
\begin{equation}\label{eq:baire-parameters}
    q_n:=n+2,\qquad T_n:=\frac1n,\qquad
    \sigma_n:=\frac{2(1-\alpha)+1/n}{q_n},
\end{equation}
and observe that $0<\sigma_n<1$ and $\sigma_n q_n>2(1-\alpha)$ hold for every $n\ge1$. 

Next, in order to simplify the notation let us denote  
\begin{align*}
Y_n &:=
L^{q_n}\bigl(\Omega\times[0,T_n];W^{\sigma_n,q_n}\bigr),
\\
D_n
&:=
\bigl\{g\in L^1\cap L^\infty:\ \theta^g\in Y_n\bigr\}.
\end{align*}
By linearity of~\eqref{eq:transport}, $D_n$ is a linear subspace of $L^1\cap L^\infty$. Moreover, by applying \cref{thm:main} with parameters $p=q_n$, $s=\sigma_n$ and $T=T_n$, we deduce that $D_n$ is a proper subspace of $L^1\cap L^\infty$, in particular it has empty interior.

Next, let us show that $D_n$ is meagre. 
For every integer $m\ge1$, consider the set
\begin{equation*}
    F_{n,m}:=\bigl\{g\in D_n:\ \lVert\theta^g\rVert_{Y_n}\le m\bigr\}.
\end{equation*}
Since $D_n=\bigcup_{m\ge1}F_{n,m}$ and each $F_{n,m}$ has empty interior, it suffices to show that $F_{n,m}$ is closed in $L^1\cap L^\infty$ for every $n,m$.
To see this, let $(g_j)_{j \in \mathbb{N}} \subset F_{n,m}$ be a sequence such that $g_j \to g$; since $Y_n$ is reflexive, by Banach-Alaoglu there exists a (non-relabeled) subsequence such that $\theta^{g_j} \rightharpoonup \Theta$ in $Y_n$, with $\| \Theta\|_{Y_n} \le m$ by lower semicontinuity of the norm with respect to weak convergence. 
In addition, arguing as in the proof of Lemma~\ref{lem:graph}, we have that $\theta^{g_j} \to \theta^g$ in $L^{q_n}(\Omega \times [0,T_n] \times \R^d)$; therefore $\Theta = \theta^g$ and $F_{n,m}$ is closed.

As a consequence, by Baire category theorem, we deduce that
\begin{equation*}
    \mathcal G:=(L^1\cap L^\infty)\setminus\bigcup_{n\ge1}D_n
    =\bigcap_{n,m\ge1}\bigl((L^1\cap L^\infty)\setminus F_{n,m}\bigr)
\end{equation*}
is a dense $G_\delta$ set in $L^1\cap L^\infty$. 
In addition, we have by construction that for every $g\in\mathcal G$ and integer $n \geq 1$, it holds $\theta^g \notin  Y_n$.

In order to conclude the proof, fix $g\in\mathcal G$ and suppose, for the sake of contradiction, that $\theta^g \in L^p_{\omega,T}W^{s,p}$ for some $2<p<\infty$, $T>0$ and $s>0$ such that $sp>2(1-\alpha)$.

Recalling~\eqref{eq:baire-parameters}, we can choose $n$ large enough so that 
\begin{align*}
q_n>p, \qquad
T_n<T, \qquad
\sigma_n q_n < sp.
\end{align*}
In particular, by the definition of Gagliardo seminorm, using ~\eqref{eq:contraction} and the embedding $W^{s,p}\hookrightarrow W^{r_n,p}$ with $r_n:= \frac{\sigma_n q_n}{p}$, we get for $\mathbb{P} \otimes \mathrm{d}t$-almost every $(\omega,t) \in \Omega \times [0,T_n]$
\begin{align*}
[\theta_t^g]_{W^{\sigma_n,q_n}}^{q_n}
&=
\int_{\R^d}\frac{\lVert\delta_h\theta_t^g\rVert_{L^{q_n}}^{q_n}}{|h|^{d+\sigma_n q_n}}\dd h
\\
&\le 
\bigl(2\lVert g\rVert_{L^\infty}\bigr)^{q_n-p}
\int_{\R^d}\frac{\lVert\delta_h\theta_t^g\rVert_{L^p}^p}
{|h|^{d+r_n p}}\dd h
\\
&=
\bigl(2\lVert g\rVert_{L^\infty}\bigr)^{q_n-p}[\theta_t^g]_{W^{r_n,p}}^p
\\
&\lesssim
\bigl(2\lVert g\rVert_{L^\infty}\bigr)^{q_n-p}\lVert \theta_t^g\rVert_{W^{s,p}}^p.
\end{align*}
Hence, taking expectations and integrating over $[0,T_n]$, and recalling that $\theta^g \in L^{q_n}(\Omega \times [0,T_n] \times \R^d)$ by ~\eqref{eq:contraction}, we get 
\begin{equation*}
\int_0^{T_n}\E\left[\lVert\theta_t^g \rVert_{W^{\sigma_n,q_n}}^{q_n}\right]\dd t<\infty,
\end{equation*} 
in contradiction with $\theta^g \notin  Y_n$.
\end{proof}

\section*{Acknowledgements}
M.B.\ has been supported by the ERC/EPSRC Horizon Europe Guarantee (EP/X020886/1).
M.B.\ is a member of the Gruppo Nazionale per l'Analisi Matematica, la Probabilità e le loro Applicazioni (GNAMPA) of the Istituto Nazionale di Alta Matematica (INdAM).
M.B.\ thanks OpenAI for providing access to ChatGPT through the ChatGPT for Academic Researchers programme.

U.P.\ has received funding from the Swiss National Science Foundation under the SNSF Ambizione grant No. 233216.

\section*{AI statement}
The counterexample of \cref{thm:main} has been found by ChatGPT 5.6 Sol. 
ChatGPT 6.3 Astra has been used for typesetting and proofreading.
The authors take full responsibility for the correctness of this work.

\bibliographystyle{plain}
\bibliography{\ArticleBibliography}

\end{document}